\documentclass[11pt,a4paper]{article}
\usepackage[T1]{fontenc}
\usepackage{lmodern,amsmath,amssymb,amsthm,booktabs,array,longtable}
\usepackage[margin=28mm]{geometry}
\usepackage[protrusion=true,expansion=true]{microtype}
\usepackage[hidelinks]{hyperref}
\usepackage{xcolor}
\usepackage{tabularx}
\newcolumntype{Y}{>{\raggedright\arraybackslash}X}
\newtheorem{theorem}{Theorem}
\newtheorem{lemma}[theorem]{Lemma}
\newtheorem{corollary}[theorem]{Corollary}
\theoremstyle{definition}

\newcommand{\N}{\mathbb N}
\newcommand{\Z}{\mathbb Z}
\newcommand{\Q}{\mathbb Q}
\newcommand{\R}{\mathbb R}

\title{Resonance and instability in divisor-perturbed Collatz maps:\\cycles, parity statistics and denominator escape}
\author{Russell Beale\\ \\School of Computer Science, University of Birmingham\\Edgbaston, Birmingham, B15 2TT, UK \\ \\ R.Beale@bham.ac.uk}
\date{9 December 2026}
\begin{document}
\maketitle
\begin{abstract}
We examine two ways of perturbing the divisor in the shortcut Collatz map. For the integer-valued floor map $F_d(n)=\lfloor(3^{b(n)}n+b(n))/d\rfloor$, with $b(n)=n\bmod2$, we prove that every resonance $d=3^{k/\ell}$, $0<k<\ell$, $\gcd(k,\ell)=1$, supports positive integer cycles of least period $\ell$ with arbitrarily large minimum, realising every parity word of that length and weight. Strict inequalities make any finite collection of these cycles persistent under parameter perturbations. As an explicit specialisation of classical relatively prime Collatz mapping theory, for rational $d=p/q$ with even $p$ coprime to $3q$, the joint parity and remainder code gives a bijection modulo $p^t$ and exact uniform parity-word frequencies. If $d>\sqrt3$, almost every integer eventually falls below its starting value in natural density. The distinguishing result is that, with multiplier three and additive constant one fixed, divisors arbitrarily close to two can have as many large cycles as desired while retaining the ordinary finite parity frequencies and density-one descent. A second, unrounded rational deformation preserves arbitrarily long parity prefixes uniformly in integer starts but forces their reduced denominators to grow without bound for sufficiently small perturbations. We also establish rigidity of pointwise parity preservation. The principal arithmetic and resonance existence proofs are kernel-checked in Lean 4; the verification section specifies the scope of the checked results and derived corollaries. Neither deformation establishes or disproves the original conjecture.
\end{abstract}

\section{Introduction}
One way of approaching a difficult mathematical problem is to change one of its parameters. If the resulting system is easier to understand, it may be possible to establish a property for the simpler system and then determine whether it persists as we move back towards the original one. The question here is whether such an approach is informative for the Collatz conjecture. In particular, can we learn something about the role of division by two by examining what happens when we divide by a nearby number instead?

The original conjecture asks whether every positive integer eventually reaches one under the rule which halves an even number and sends an odd number $n$ to $3n+1$. Since the latter is even, we combine it with a subsequent halving and work with the shortcut map
\[
T(n)=\begin{cases}n/2&n\text{ even},\\(3n+1)/2&n\text{ odd}.\end{cases}
\]
The conjecture is then that every positive integer eventually enters the cycle $1,2,1,\ldots$. Both branches now involve division by two, so replacing this divisor by a real parameter $d$ leaves the multiplier and additive constant unchanged. There is, however, an immediate difficulty: division by a different number need not produce an integer. Either we retain the integer domain by rounding down, or we retain exact arithmetic and extend the meaning of parity to an appropriate domain of rationals. We investigate both possibilities, rather than assuming that the two modifications have the same dynamics.

Consider first the rounded map. If a trajectory has $k$ odd steps in $\ell$ steps, its multiplicative contribution is $3^k/d^\ell$. At $d=3^{k/\ell}$ this contribution is exactly one. We call such a divisor a resonance. For instance at $d=\sqrt3$ the rounded map has the cycle $9,16,9$, since $\lfloor28/\sqrt3\rfloor=16$ and $\lfloor16/\sqrt3\rfloor=9$. What is less evident is whether the balance of multiplicative factors can be translated into a general existence result for integer cycles. Rounding affects the parity of the next state and hence the operation that is performed; the choices cannot be made independently of one another. The first result of this paper establishes that, at each resonance with $k/\ell$ reduced, every parity word of the indicated length and weight is realised by a cycle of least period $\ell$, with minimum as large as desired. The construction makes each rounding inequality strict. It follows that a finite collection of such cycles persists under sufficiently small changes in the divisor.

Why is this relevant to the ordinary conjecture? The finite parity words of the shortcut map are exactly uniformly distributed over residue classes \cite{terras,everett}; this property underlies many arguments about the stopping behaviour of Collatz trajectories. For generalised residue-class affine maps, the work of Matthews and Watts \cite{matthewswatts1984,matthewswatts1985} gives conditions under which the analogous coding and density-one descent results hold. A class of rational divisors satisfies precisely these conditions. This allows us to ask whether the statistical properties used in the ordinary setting distinguish it from nearby maps with many cycles. They do not: for any prescribed finite number of cycles and any bound on their minima, we construct a rational divisor arbitrarily close to two from below for which these cycles coexist with exact uniform finite parity frequencies and density-one descent. The result concerns descent below the starting value, not convergence of every orbit. The minimum of a nontrivial cycle is an example of a value that can remain exceptional despite a density-one descent theorem.

It might be argued that the discrepancy is a consequence of introducing rounding rather than of changing the divisor. We therefore also consider an unrounded family on rationals with odd denominator. Its parameters approach two in both the real metric and the sense of binary congruence. For any prescribed finite horizon, all integer starts have the same parity decisions as in the ordinary map for a sufficiently close member of the family. Nevertheless, for each fixed positive integer start, all sufficiently close members of this family have strictly increasing reduced denominators after the first step. Their rational trajectories cannot become periodic. This is a statement about arithmetic height, not divergence of the real-valued states. Conversely, there are rational cycles in the same family, demonstrating the importance of distinguishing the starting domain from the values visited by the trajectory.

Taken together, these results distinguish the preservation of finite arithmetic or statistical properties from preservation of global dynamics. Our purpose is to identify what information is lost in these particular parameter changes and, consequently, what a proof based on such a change would still have to establish. The results neither establish nor contradict the conjecture at divisor two.

\section{Definitions and main results}
Write $\N=\{0,1,2,\ldots\}$ and $b(n)=n\bmod2\in\{0,1\}$. Let
\begin{equation}
 A(n)=3^{b(n)}n+b(n),\qquad F_d(n)=\left\lfloor\frac{A(n)}d\right\rfloor,\qquad d>1.
 \label{eq:floor}
\end{equation}
The domain is the nonnegative integers; zero is included because, for $d>2$, a small positive input can map to zero. All cycles constructed in this paper are positive. In particular $F_2=T$. A parity word of length $t$ records the parities of $n,F_d(n),\ldots,F_d^{t-1}(n)$. A cycle has least period $\ell$ if its initial state first returns after exactly $\ell$ steps. Its minimum is the least of its $\ell$ states. A cycle is \emph{strict} if each of its edges $x\mapsto y$ satisfies
\begin{equation}
 0<A(x)-dy<d.\label{eq:strict}
\end{equation}
In contrast, a usual floor edge permits equality on the left. Strictness is the key to persistence under small changes in $d$.

\begin{theorem}[Resonant cycles]\label{thm:res}
Let $0<k<\ell$ be integers with $\gcd(k,\ell)=1$, and $d=3^{k/\ell}$. For every binary word $b_0,\ldots,b_{\ell-1}$ of weight $k$ and every $M\in\N$, there exists a strict positive integer cycle for $F_d$ of least period $\ell$, with the indicated parity word and every state greater than $M$.
\end{theorem}
The coprimality condition serves two purposes: it supplies rational linear independence in the approximation argument, and it forces the constructed cycle to have the asserted least period rather than just a period dividing $\ell$.

\begin{theorem}[Uniform parity and descent for rational divisors]\label{thm:stat}
Let $p,q$ be positive integers with $p=2r$, $r\geq1$, $\gcd(p,q)=\gcd(p,3)=1$, and $d=p/q>1$. For each $t$, every binary parity word of length $t$ occurs exactly $r^t$ times among the starting residues modulo $p^t$. If $p^2>3q^2$, then for every positive integer $H$ there are integers $t>0$ and $X_0$ such that, for all integers $X\geq X_0$,
\begin{equation}
 H\#\{0\leq n<X:F_d^t(n)\geq n\}\leq X.\label{eq:density}
\end{equation}
In particular the positive integers with some iterate strictly below their initial value have natural density one.
\end{theorem}
These theorems apply to the same map but address different questions. The first establishes existence of specific orbits. The second estimates the proportion of initial integers with a certain finite-horizon property. Their combination is not a universal convergence statement.

\section{Resonances: constructing exact integer cycles}
\subsection{Balancing a real trajectory}
Fix the hypotheses of Theorem~\ref{thm:res}. Define $S_i=\sum_{j<i}b_j$ and
\[
 \alpha_i=\frac{3^{S_i}}{d^i},\qquad w_i=\frac1{d\alpha_{i+1}}\quad(0\leq i<\ell).
\]
Then $\alpha_0=\alpha_\ell=1$, and $d\alpha_{i+1}=3^{b_i}\alpha_i$. Choose
\begin{equation}
 \rho=\frac{\sum_{i<\ell}b_iw_i}{\sum_{i<\ell}w_i},\qquad
 \beta_i=\alpha_i\sum_{j<i}(b_j-\rho)w_j.\label{eq:balance}
\end{equation}
All weights are positive; since the word has at least one zero and one one, $0<\rho<1<d$. The choice of $\rho$ ensures $\beta_0=\beta_\ell=0$, and direct subtraction gives
\begin{equation}
 d\beta_{i+1}=3^{b_i}\beta_i+b_i-\rho.\label{eq:beta}
\end{equation}
For any real $N$, put $z_i(N)=\alpha_i N+\beta_i$. These real values begin and end at $N$ and satisfy
\begin{equation}
 3^{b_i}z_i(N)+b_i-dz_{i+1}(N)=\rho.\label{eq:realcycle}
\end{equation}
Thus we have produced a closed real trajectory with a deliberately chosen, constant rounding residual strictly between zero and $d$. This is not yet an integer cycle. We need the real values to lie close to integers of their specified parities, all at the same time.

\subsection{Rational linear independence of the slopes}
\begin{lemma}\label{lem:indep}
The numbers $1,\alpha_1,\ldots,\alpha_{\ell-1}$ are linearly independent over $\Q$.
\end{lemma}
\begin{proof}
Put $s=3^{1/\ell}$. The polynomial $X^\ell-3$ is irreducible over $\Q$ by Eisenstein's criterion at the prime 3. Consequently $1,s,\ldots,s^{\ell-1}$ are linearly independent over $\Q$. Since $d=s^k$, for $0\leq i<\ell$ the exponent $ki$ reduces modulo $\ell$ to a distinct residue: coprimality makes multiplication by $k$ a permutation. The number $d^i=s^{ki}$ is therefore a nonzero rational multiple of the corresponding distinct power of $s$. This proves independence of $1,d,\ldots,d^{\ell-1}$. Multiplication of a purported relation among $d^{-i}$ by $d^{\ell-1}$ reverses the power list and gives a relation among these independent powers. Finally each $\alpha_i$ is obtained by multiplying $d^{-i}$ by the nonzero rational factor $3^{S_i}$. Independence is preserved.
\end{proof}
The relevant property is rational \emph{linear} independence, not algebraic independence: the slopes are algebraic numbers.

\subsection{Simultaneous approximation}
We use the following inhomogeneous form of Kronecker's approximation theorem. A proof is included because it supplies the analytical dependency of the resonance result and is also formalised in Lean.
\begin{lemma}[Simultaneous approximation]\label{lem:kronecker}
Suppose $1,a_1,\ldots,a_m$ are linearly independent over $\Q$. For any real $c_1,\ldots,c_m$, $\varepsilon>0$ and integer $K\geq0$, there exist an integer $t\geq K$ and integers $v_i$ such that $|ta_i+c_i-v_i|<\varepsilon$ for all $i$.
\end{lemma}
\begin{proof}
On the torus $G=(\R/\Z)^m$ let $a$ denote the vector $(a_i)$ modulo one. Its integer multiples form a subgroup; let $L$ be its closure. For $u\in\Z^m$ write $\chi_u(x)=\exp(2\pi i\sum u_jx_j)$. The independence assumption means $\chi_u(a)\ne1$ whenever $u\ne0$. Haar probability measure on $L$ is translation invariant by $a$. Therefore the integral of each such nontrivial character over $L$ is zero: translating multiplies it by $\chi_u(a)$ without changing the integral. The same conclusion holds for Haar probability measure on $G$; the trivial character has integral one for both measures.

The finite linear combinations of these characters form a self-conjugate unital algebra separating points of $G$. The complex Stone--Weierstrass theorem implies uniform density in the continuous functions on $G$. Since both integration functionals are bounded by the sup norm, agreement on characters implies agreement on all continuous functions. If $L$ were a proper closed subset of $G$, the continuous distance to $L$ would integrate to zero on $L$ and to a strictly positive value on $G$, because Haar measure on $G$ is positive on nonempty open sets. Hence $L=G$.

In a compact group the closure of the nonnegative multiples of an element contains all its integer multiples. Indeed, recurrence of multiples near the identity follows by compactness (or, if the element has finite order, by periodicity); this approximates the negative multiples by nonnegative ones. Thus nonnegative multiples of $a$ are dense, as is any tail obtained by translation by $Ka$. Approximate the vector $(-c_i)$ modulo one to within $\varepsilon$ in each coordinate. Taking integer representatives of the coordinate differences yields the claimed inequalities.
\end{proof}

\subsection{Rounding while preserving the parity word}
\begin{proof}[Proof of Theorem~\ref{thm:res}]
Choose $\eta>0$ such that $\eta\leq1$ and
\[
 (3+d)\eta<\min(\rho,d-\rho).
\]
For instance one may use the minimum of $1$ and $\min(\rho,d-\rho)/(2(3+d))$. By Lemma~\ref{lem:indep}, Lemma~\ref{lem:kronecker} applies to the $\ell-1$ slopes with indices $1$ through $\ell-1$. Take the starting value $N=b_0+2t$ and set
\[
 c_i=\tfrac12(\alpha_i b_0+\beta_i-b_i).
\]
Choose $t$ as large as required and integers $v_i$ satisfying $|t\alpha_i+c_i-v_i|<\eta/2$. Put $x_0=x_\ell=N$ and $x_i=b_i+2v_i$ for $1\leq i<\ell$. Then $x_i\equiv b_i\pmod2$ and $|x_i-z_i(N)|<\eta$ at each index, with zero error at both endpoints. As all $\alpha_i>0$ and the index set is finite, choosing the lower bound on $t$ sufficiently large makes every $x_i>M$.

Write $e_i=x_i-z_i(N)$. From \eqref{eq:realcycle},
\[
 A(x_i)-dx_{i+1}=\rho+3^{b_i}e_i-de_{i+1}.
\]
The difference from $\rho$ has absolute value less than $(3+d)\eta$, so $0<A(x_i)-dx_{i+1}<d$. It follows that $F_d(x_i)=x_{i+1}$ exactly. In particular $x_\ell=x_0$ and the orbit has period $\ell$. If the least period were $j<\ell$, then $j\mid\ell$ by the division algorithm applied to the return times. The word would be a repetition of $\ell/j$ identical length-$j$ words, forcing $\ell/j\mid k$. Coprimality gives $\ell/j=1$, a contradiction. Thus the least period is exactly $\ell$.
\end{proof}
Since $M$ can be chosen beyond the maximum state of any finite collection of cycles, infinitely many distinct cycles exist for each indicated word at its resonance.

\section{Parameter persistence and topological consequences}
\begin{lemma}[Persistence of a finite collection]\label{lem:persistence}
A finite collection of strict positive integer cycles for a divisor $d_0>1$ persists, with exactly the same states and edges, throughout some open interval containing $d_0$.
\end{lemma}
\begin{proof}
For every edge $x\mapsto y$ in the collection, strictness says $A(x)/(y+1)<d_0<A(x)/y$. Here $y>0$. Intersect the finitely many open intervals so obtained, and intersect with $(1,\infty)$. The intersection is open and contains $d_0$. Every edge remains strict there; determinism ensures that its cycle and least period are unchanged.
\end{proof}
The resonances $3^{k/\ell}$ for reduced rational exponents in $(0,1)$ are dense in $(1,3)$, since rational numbers are dense and $u\mapsto3^u$ is continuous and strictly increasing. We obtain the following direct consequences of Theorem~\ref{thm:res} and Lemma~\ref{lem:persistence}.
\begin{corollary}[Dense open sets of large cycles]\label{cor:open}
For any positive integers $J$ and $M$, the parameters in $(1,3)$ with at least $J$ distinct strict positive cycles, all with minimum greater than $M$, form an open dense subset of $(1,3)$.
\end{corollary}
\begin{proof}
Openness follows from Lemma~\ref{lem:persistence}. Every resonance belongs to the set: apply Theorem~\ref{thm:res} repeatedly, each time increasing the lower bound beyond every state already constructed. Density follows from density of the resonances.
\end{proof}
\begin{corollary}[Topological genericity]\label{cor:generic}
A dense $G_\delta$ subset of $(1,3)$ consists of divisors for which the map has infinitely many distinct strict positive cycles with unbounded minima.
\end{corollary}
\begin{proof}
For each $M\geq1$, let $U_M$ be the open dense set of divisors admitting a strict cycle with minimum greater than $M$. The open interval $(1,3)$ is a Baire space, so $\bigcap_M U_M$ is dense and is a $G_\delta$. Membership gives arbitrarily large minima and hence infinitely many distinct cycles.
\end{proof}
This is a topological statement, not a Lebesgue-measure assertion. Neither corollary asserts that an explicitly specified rational parameter has infinitely many cycles. The parameter may depend on the required finite number and minimum of cycles.

\section{Joint parity and remainder coding}
Take $d=p/q$ in lowest terms, with $p=2r$ and $\gcd(p,3)=1$. Integer division gives
\begin{equation}
 qA(n)=pF_d(n)+R(n),\qquad 0\leq R(n)<p.\label{eq:division}
\end{equation}
The numerator $A(n)$ is always even; since $p$ is even, so is $R(n)$. The pair $(b(n),R(n)/2)$ is a symbol in $\{0,1\}\times\{0,\ldots,r-1\}$, an alphabet of size $p$. We record one such symbol at each step. On the class $n\equiv c\pmod p$, write $m_c=q3^{b(c)}$ and $s_c=qb(c)-R(c)$. Then $F_d(n)=(m_cn+s_c)/p$, with $\gcd(m_c,p)=1$. This is exactly the relatively prime type of the Matthews--Watts generalised Collatz mapping \cite{matthewswatts1984,matthewswatts1985}. The joint symbol is a relabelling of the residue class. The following self-contained proof therefore specialises the classical residue-itinerary correspondence rather than claiming a new general coding theorem.

\begin{lemma}[Joint-code bijection]\label{lem:code}
For every $t\geq0$, the length-$t$ joint parity/remainder word is determined by the starting value modulo $p^t$. Conversely every word over the $p$-symbol alphabet is realised by exactly one starting residue modulo $p^t$.
\end{lemma}
\begin{proof}
For one step, fixing $b\in\{0,1\}$ and writing $n=2j+b$ gives
\[
 A(n)=2\cdot3^b j+(3^b+1)b.
\]
The value of $qA(n)/2$ modulo $r$ varies bijectively with $j$ modulo $r$, since $q3^b$ is coprime to $r$. Thus the pair specifies exactly one residue modulo $p$. More generally, if $n'=n+p^t h$ then the first parity and remainder coincide for $t\geq1$ and the images differ by $q3^{b(n)}p^{t-1}h$. This proves invariance of the length-$t$ code by induction. To prove injectivity, equality of first symbols implies $n'\equiv n\pmod p$. Write $n'-n=ph$. The images differ by $q3^{b(n)}h$, and equality of their remaining codes forces divisibility by $p^{t-1}$ by induction. Since $q3^{b(n)}$ is a unit modulo $p$, this implies $p^{t-1}\mid h$, giving $n'\equiv n\pmod{p^t}$. The $p^t$ residues and $p^t$ words are finite sets of equal size, so injectivity implies bijectivity.
\end{proof}
\begin{corollary}[Parity fibres]\label{cor:fibres}
Every parity word of length $t$ occurs in exactly $r^t$ residues modulo $p^t$, and hence has asymptotic frequency $2^{-t}$ over the starting integers.
\end{corollary}
\begin{proof}
For a fixed parity word the second coordinates of the joint code can independently take any of $r$ values in each position. The bijection gives precisely $r^t$ starting residues. Counting complete blocks of length $p^t$ and the final incomplete block gives asymptotic frequency $r^t/p^t=2^{-t}$.
\end{proof}
For $p=2,q=1$ the alphabet has two symbols and no remainder freedom, recovering the familiar ordinary parity coding. For $p>2$ the joint coding is larger, and uniform parity alone no longer identifies a starting residue modulo the natural period of the coding. This is a structural difference, even though the parity frequencies coincide.

\section{Descent in natural density}
\subsection{An affine estimate}
For a step with parity $b_i$ along an orbit, \eqref{eq:floor} yields $F_d(n)\leq(3^{b_i}n+1)/d$. Let $w$ be the parity word of length $t$ from $n$, and $s(w)$ its number of ones. Repeated substitution gives
\begin{equation}
 F_d^t(n)\leq \frac{3^{s(w)}}{d^t}n+E_t,\qquad
 E_t=\frac1d\sum_{i=0}^{t-1}(3/d)^i.\label{eq:affineq}
\end{equation}
The upper error bound depends only on $t,d$, not on the start or its word. This follows by induction, bounding the amplification of each additive term by $3/d$. A rounded trajectory with coefficient less than one must therefore descend at that time provided the starting value is sufficiently large compared with the error. The important issue is how frequently such coefficients occur.

\subsection{Exact word statistics}
Under the uniform distribution on length-$t$ binary words the number of ones $S$ has mean $t/2$ and variance $t/4$. Equivalently the imbalance $2S-t$ has mean zero and second moment $t$. These identities follow by summing the independent coordinate functions over all $2^t$ words, or by pairing words differing in a single coordinate; they do not assume that a particular infinite orbit is random.

\begin{proof}[Proof of Theorem~\ref{thm:stat}]
The parity assertion is Corollary~\ref{cor:fibres}. Suppose $d>\sqrt3$ and choose $\delta>0$ with $1/2+\delta<\log_3 d$. For any word with $S\leq(1/2+\delta)t$, the multiplicative coefficient in \eqref{eq:affineq} is at most $\lambda_t=(3^{1/2+\delta}/d)^t<1$. The fraction of words failing this criterion is at most $1/(4\delta^2t)$ by Chebyshev's inequality. For any fixed positive integer $H$, take $t$ large enough that this fraction is at most $1/(2H)$. Above the finite threshold $N_t>E_t/(1-\lambda_t)$, every integer having a favourable word strictly descends at time $t$.

By Corollary~\ref{cor:fibres}, the proportion of unfavourable residues modulo $p^t$ equals the proportion of unfavourable words. Among $0\leq n<X$, at most $X/(2H)+p^t$ have unfavourable words, and at most $N_t+1$ are at or below the numerical threshold. For $X\geq2H(p^t+N_t+1)$ this gives the bound \eqref{eq:density}. The set of integers with no strictly smaller iterate is contained in the set counted in \eqref{eq:density} for every $H$, so it has natural density zero.
\end{proof}
The same estimate can be obtained using a rational threshold, an integer power inequality and the second moment over the finite word space; this is the form used in the formalisation. It establishes the quantified estimate \eqref{eq:density}, which is stronger than an informal assertion of negative expected drift. The logarithmic explanation above gives the interpretation of the threshold $d>\sqrt3$.

\section{Statistically similar maps can have many large cycles}
\begin{lemma}[Density of compatible rational parameters]\label{lem:rationaldense}
The reduced fractions $p/q$ with positive even $p$, $\gcd(p,q)=\gcd(p,3)=1$, are dense in $(1,3)$.
\end{lemma}
\begin{proof}
Choose $q=3^j$ and numerators $p=6m+2$, $m\geq0$. These are even, not divisible by three, and coprime to $q$. Their spacing is $6/3^j$, which tends to zero. Any fixed open subinterval of $(1,3)$ contains one of these fractions for sufficiently large $j$.
\end{proof}
\begin{corollary}[Arbitrarily close countermodels]\label{cor:countermodel}
For every $\varepsilon>0$ and positive integers $J,M$, there is a rational $d$ with $\sqrt3<d<2$, $|d-2|<\varepsilon$, satisfying the hypotheses of Theorem~\ref{thm:stat}, such that $F_d$ has at least $J$ distinct strict positive cycles with all their states greater than $M$. It has uniform finite parity-word frequencies and natural-density-one descent.
\end{corollary}
\begin{proof}
The interval $(\max(\sqrt3,2-\varepsilon),2)$ is nonempty. By Corollary~\ref{cor:open} the set of parameters with the required cycles intersects it in a nonempty open set. Lemma~\ref{lem:rationaldense} supplies a compatible rational parameter in this set. Apply Theorem~\ref{thm:stat}.
\end{proof}
The qualifier ``countermodel'' refers to a proposed inference, not to the Collatz conjecture. The existence of these models refutes an implication from uniform parity statistics and density-one descent alone to absence of large cycles in the class under study. It does not rule out arguments that exploit additional properties of the ordinary map, nor prove the existence of a nontrivial ordinary Collatz cycle.

\section{The endpoint at two and parity rigidity}
\subsection{Finite-horizon agreement is not uniform globally}
For $1<d<2$ one has $A(n)=2T(n)$, and
\begin{equation}
 F_d(n)=T(n)\quad\Longleftrightarrow\quad (2-d)T(n)<d.\label{eq:endpoint}
\end{equation}
Indeed $2T(n)/d=T(n)+(2-d)T(n)/d$, so equality of the floors is equivalent to the nonnegative second term being less than one. In the rational model the exact criterion is $(2q-p)T(n)<p$. For each fixed finite ordinary trajectory, one can choose $d$ sufficiently close to two from below so the criterion holds at each state. The whole finite perturbed trajectory then agrees by induction. This observation does not supply a single parameter interval valid for all starting integers and all times. In particular the cycle minima of Corollary~\ref{cor:countermodel} may lie outside any preassigned finite horizon or state range.

\begin{theorem}[Even-input parity rigidity]\label{thm:mod4}
Let $1<d=p/q\leq2$ be rational. If the output parity $F_d(4m)\bmod2$ is constant over positive integers $m$, then $d=2$.
\end{theorem}
\begin{proof}
Write $4q=ap+r$ with $0\leq r<p$; then $2\leq a<4$. For $m=p$, the value is $4q$ (even), while for $m=p+1$ it is $4q+a$. Constancy of the parity forces $a=2$. If $r>0$, the value at $m=p-1>0$ is $4q-\lceil4q/p\rceil=4q-3$, odd, a contradiction. Thus $r=0$ and $4q=2p$, giving $d=2$.
\end{proof}
\begin{theorem}[Rigidity of the entire parity itinerary]\label{thm:rigid}
Let $S:\N\to\N$ satisfy $S^i(n)\bmod2=T^i(n)\bmod2$ for every $n,i\in\N$. Then $S=T$.
\end{theorem}
\begin{proof}
The ordinary parity itinerary is injective: equality of the first $t$ parities forces equality modulo $2^t$ by Lemma~\ref{lem:code} at $p=2,q=1$. Equality for every $t$ forces equality of the nonnegative integers. By the hypothesis applied to $S(n)$ and to $n$, the ordinary parity itinerary of $S(n)$ agrees with that of $T(n)$: both have the parity of $S^{i+1}(n)$ at position $i$. Injectivity gives $S(n)=T(n)$.
\end{proof}
This distinguishes uniform \emph{frequencies} of finite parity words from equality of \emph{individual} parity itineraries. The former is robust across a class of rational floor maps; the latter, if required everywhere and at every time, fixes the ordinary map completely.

\section{An unrounded rational deformation}
The preceding maps preserve integers by discarding fractional parts. We now consider an alternative in which all fractions are retained. Let $\Q_{(2),\geq0}$ denote the nonnegative rationals with odd denominator in lowest terms. Parity of $x=u/v$ in this set is $u\bmod2$; multiplying numerator and denominator by an odd integer does not alter this parity. For positive odd integers $P,Q$ put $d=2P/Q$ and define
\begin{equation}
 U_d(x)=\frac{Q}{2P}(3^{b(x)}x+b(x)),\qquad x\in\Q_{(2),\geq0}.\label{eq:unrounded}
\end{equation}
If $b(x)=0$, the numerator of $x$ is even; if $b(x)=1$, then $3u+v$ is even. Division by two therefore leaves an odd denominator, and subsequent multiplication by $Q/P$ retains this property. The map at $d=2$ agrees with $T$ on integers. We use $P,Q$ instead of $p,q$ here to make clear that the exact rational map is not the floor-rounded map of Section 5.

\subsection{A family approaching the original divisor}
For $j\geq1$ take
\begin{equation}
 P_j=3^{2j},\qquad Q_j=3^{2j}+2^j,\qquad d_j=2P_j/Q_j.\label{eq:params}
\end{equation}
Both $P_j,Q_j$ are odd, and $Q_j$ is coprime to three. Moreover $1<d_j<2$ and
\[
 0<2-d_j=\frac{2^{j+1}}{3^{2j}+2^j}\leq 2^{1-j},
\]
using $3^{2j}\geq2^{2j}$. Thus $d_j\to2$ in the ordinary real metric. It also approaches two in the binary congruence sense, because $P_j\equiv Q_j\pmod{2^j}$ and these denominators are odd.

\begin{lemma}[Agreement modulo powers of two]\label{lem:modpow}
For $x=u/v$ with $v$ odd and an integer $n$, say $x\equiv n\pmod{2^k}$ if $u\equiv vn\pmod{2^k}$. If $x\equiv n\pmod{2^{k+1}}$ and $P\equiv Q\pmod{2^k}$ for odd $P,Q$, then
\[
 U_{2P/Q}(x)\equiv T(n)\pmod{2^k}.
\]
\end{lemma}
\begin{proof}
The congruence modulo $2^{k+1}$ first ensures identical parity $b$ of $x$ and $n$. The numerators $3^bu+bv$ and $v(3^bn+b)$ are both even and congruent modulo $2^{k+1}$. Dividing by two preserves congruence modulo $2^k$. Multiply by $Q$ and use $Q\equiv P\pmod{2^k}$; with denominator $Pv$ the resulting congruence is exactly the one asserted. This reasoning uses integer representatives and so does not depend on having reduced the fraction.
\end{proof}
\begin{theorem}[Uniform finite parity agreement]\label{thm:prefix}
For every integer $n\geq0$, every $j\geq1$ and $0\leq t\leq j$,
\[
 b(U_{d_j}^t(n))=T^t(n)\bmod2.
\]
More strongly, $U_{d_j}^t(n)\equiv T^t(n)\pmod{2^{j+1-t}}$ for $0\leq t\leq j+1$.
\end{theorem}
\begin{proof}
At $t=0$ the states agree exactly. Apply Lemma~\ref{lem:modpow} successively, decreasing the exponent of two by one at each step. The needed congruence of $P_j$ and $Q_j$ holds at every exponent at most $j$. When $t\leq j$, the resulting modulus is at least two and therefore gives parity equality.
\end{proof}
This is a uniform guarantee over all integer starting values, unlike the finite-horizon floor agreement of \eqref{eq:endpoint}. But it is a finite-horizon guarantee only. The next result shows that eventual rational periodicity behaves very differently.

\subsection{Denominator escape}
\begin{lemma}[A denominator trap]\label{lem:trap}
Let $P=3^a$ with $a\geq2$, and let $Q$ be a positive odd integer not divisible by three. If $x=u/3^e>0$ in lowest terms with $e\geq2$, then the reduced denominator of $U_{2P/Q}(x)$ is $3^{e+a}$ if $u$ is even, and $3^{e+a-1}$ if $u$ is odd.
\end{lemma}
\begin{proof}
For even $u$, the next value is $Q(u/2)/3^{e+a}$, whose numerator is not divisible by three. For odd $u$ the next value is
\[
 \frac{Q(3u+3^e)}{2\,3^{e+a}}=
 \frac{Q((u+3^{e-1})/2)}{3^{e+a-1}}.
\]
The parenthesised numerator is an integer because both summands are odd. It is coprime to three because $e-1\geq1$ and $u$ is coprime to three. Therefore exactly the indicated power of three is the reduced denominator. Both exponents are at least $e+a-1>e$.
\end{proof}
\begin{theorem}[Escape from every fixed positive integer]\label{thm:escape}
For every positive integer $n$ there is $J$ such that, for all $j\geq J$, the reduced denominator of $U_{d_j}^{t+1}(n)$ is a power of three at least
\[
 3^{2+t(2j-1)}\qquad (t\geq0).
\]
The rational orbit is not eventually periodic, and no value from step one onwards ever repeats.
\end{theorem}
\begin{proof}
Factor $n=3^v u$, with $3\nmid u$, and choose $j$ so $2j\geq v+2$ (for example $J=v+2$ suffices). If $n$ is even, its next value is $Q_j(u/2)/3^{2j-v}$, a reduced power-of-three denominator of exponent at least two. If $n$ is odd, the next value is $Q_j((3n+1)/2)/3^{2j}$, again with numerator coprime to three and exponent at least two. Lemma~\ref{lem:trap} applies from the first step onward, raising the exponent by at least $2j-1$ per iteration. A reduced denominator is uniquely determined by the rational value, so strictly increasing denominators prevent repetitions. In fact any positive-denominator representation of these rational values must have denominator divisible by the reduced power of three, and hence satisfies the same lower bound.
\end{proof}
An example makes the effect tangible. For $j=1$, the divisor is $18/11$ and the orbit from one begins $1\mapsto22/9\mapsto121/81\mapsto814/243\mapsto4477/2187$. The reduced denominator is a growing power of three, and parity at each rational state is the parity of its numerator. For higher $j$, arbitrarily long ordinary parity prefixes are preserved, yet the escape theorem still applies. Arithmetic height, not necessarily real magnitude, provides the obstruction to periodicity.

\subsection{Rational cycles coexist with escape}
The denominator argument applies to integer starts for sufficiently large $j$, not to every rational state. In fact exact rational cycles are easy to construct.
\begin{theorem}[Exact rational cycles]\label{thm:ratcycle}
Let $d=2P/Q>1$ with positive odd $P,Q$. For any integer $k\geq1$ satisfying $d^k>3$, the rational map $U_d$ has a positive cycle of least period $k$ with one odd step and $k-1$ even steps.
\end{theorem}
\begin{proof}
Put $D=(2P)^k-3Q^k>0$ and
\[
 x_i=\frac{(2P)^i Q^{k-i}}D,\qquad 0\leq i<k.
\]
The denominator $D$ is odd. The state $x_0$ has odd numerator and the other states have even numerators, also after reduction. Direct substitution gives
\[
 U_d(x_0)=x_{k-1},\qquad U_d(x_{i+1})=x_i\quad(0\leq i<k-1).
\]
Since $d>1$, $x_{i+1}=dx_i>x_i$ for every such index. The states are distinct, so the cycle has least period $k$.
\end{proof}
In particular every $d_j$ admits these rational cycles for sufficiently large $k$. There is no conflict with Theorem~\ref{thm:escape}: the rational cycle states are not the integer starts covered by its quantifiers. This example demonstrates why the domain and the precise notion of convergence must be specified before discussing perturbations.

\section{Relationship to earlier research and implications}
The ordinary parity-vector correspondence and density-one descent have a substantial history, especially the work of Terras and Everett \cite{terras,everett}. Lagarias's survey \cite{lagarias} describes the ordinary problem, related rational and $2$-adic extensions, and more general affine residue-class maps. The representation of the shortcut on $2$-adic integers by parity shifts is central to the work of Bernstein and Lagarias \cite{bernstein}. These results are important antecedents of the parity arguments in this paper. We do not claim originality for the ordinary parity bijection, the independent-bit counting argument, Kronecker approximation, or the affine formula for a rational cycle.

\subsection{Classical relatively prime mappings}
For rational $p/q$ satisfying our coprimality hypotheses, the representation following \eqref{eq:division} identifies the map as relatively prime type. The classical uniform residue-itinerary correspondence gives Lemma~\ref{lem:code} upon relabelling each residue by its parity and remainder. Grouping the $p/2$ symbols of each parity gives Corollary~\ref{cor:fibres}. The classical stopping-time result (see also M\"oller \cite{moller1978} and Kionke \cite{kionke2017}) applies when $\prod_{c=0}^{p-1}|m_c|<p^p$; here the product equals $q^p3^{p/2}$, so that the condition reduces precisely to $p^2>3q^2$. Thus the density-one descent theorem is also a specialisation of the established theory \cite{matthewswatts1984,matthewswatts1985,matthews1992}. We retain the elementary proofs because they make the hypotheses and the connection to the formalisation explicit. The statistical facts are therefore the starting point for the comparison, rather than its distinguishing conclusion.

\subsection{Many cycles with the divisor fixed: a comparison}
The literature on generalised Collatz cycles already includes constructions of maps having arbitrarily many cycles; see Simons \cite{simons2008}. The rational cycle formula is also classical \cite{lagarias1990}. Indeed, even ordinary parity frequencies, the ordinary negative logarithmic drift, density-one descent and any prescribed finite number of large integer cycles can coexist if the additive constant is allowed to change. To see this, choose distinct integers $k_1,\ldots,k_J\geq2$. Let $D_i=2^{k_i}-3$, and take a positive odd common multiple $B$ of the $D_i$ large enough that $B/D_i>M$ for every $i$. Consider the integer map which halves even integers and sends odd integers $n$ to $(3n+B)/2$. For each $i$, $x_i=B/D_i$ is odd and
\[
 \frac{3x_i+B}{2}=2^{k_i-1}x_i.
\]
The subsequent $k_i-1$ halvings return to $x_i$. This gives an integer cycle of least period $k_i$, entirely above $M$; the distinct periods ensure distinct cycles. The map is relatively prime type modulo two, with multipliers one and three, so it has the ordinary parity frequencies, mean logarithmic multiplier $\tfrac12\log3-\log2<0$, and density-one descent. Equivalently, the construction scales classical one-odd rational cycles into integer cycles. We give it as a comparison, not as a separate novelty claim.

Kionke \cite{kionke2017} gives a different limitation of stopping-time information for higher-rank lattices, constructing systems with density-one finite stopping times but a large lower density of divergent trajectories. Our comparison concerns one-dimensional integer cycles rather than higher-rank divergence. This comparison shows why the parameter restriction in our result matters. Corollary~\ref{cor:countermodel} changes neither the multiplier three nor the additive constant one, and permits the divisor to be constrained to an arbitrarily small one-sided neighbourhood of two. Its cycles arise from a universal construction that realises every prescribed coprime-weight word at its resonance, not just one-odd words. At irrational divisors the floor map is not a finite rational residue-class affine map: already on the even inputs in any fixed even modulus class the limiting slope is $1/d$, which is irrational. Thus the classical relatively prime mapping theory provides the statistical part at rational parameters but does not itself supply our irrational-resonance construction. The residual-set conclusion is a topological statement, not a Lebesgue-measure claim, and the rational parameter with $J$ large cycles may depend on $J$ and $M$. We do not establish a single rational parameter with infinitely many cycles.

\subsection{Perturbation and preservation of arithmetic structure}
Chamberland's continuous state-space extension \cite{chamberland1996} replaces the integer map by a smooth real map, whereas the rounded system considered here retains the integer state space and changes the divisor. The rational cycles at the ordinary divisor studied by Lagarias \cite{lagarias1990} provide a related but different perspective on the unrounded system. The one-odd rational cycle formula is classical; the point of the unrounded construction is its coexistence with uniform finite parity agreement and denominator escape for fixed integer starts as the divisor tends to two. Similarly, full-itinerary rigidity follows from the injectivity of ordinary parity coding \cite{bernstein}. These connections separate the arithmetic and dynamical ingredients of the argument from the restrictions placed on the parameter family. The prescribed-word resonance construction and the coexistence results concern perturbations of the divisor alone, with the multiplier and additive constant held fixed.

The results suggest three distinctions that matter for approaches to the ordinary conjecture. First, agreement of the map on any finite region does not imply agreement of its global cycle structure. Second, exact finite parity frequencies and almost-everywhere descent are compatible with arbitrarily many arbitrarily large cycles in nearby maps. Third, parity agreement at each fixed finite time is quite different from preservation of the entire parity itinerary. The latter forces rigidity on the integer domain, whereas the former admits the exact rational escape family. None of these distinctions gives a nontrivial cycle or a divergent orbit for the ordinary map itself.

\section{Formal verification and reproducibility}\label{sec:verification}
Two complementary formalisation layers have been developed in Lean 4.19.0. The elementary arithmetic layer, \texttt{Perturbations\_v2.lean}, contains 138 theorem declarations and uses only Lean's core libraries. It encodes the floor map by natural-number division; for the unrounded rational model it uses numerator--denominator pairs with equality by cross multiplication. Odd-denominator invariance and compatibility with rational equality are proved explicitly. In particular denominator growth is not an artefact of failing to reduce stored fractions: the lower bound holds for every positive-denominator representation of the value.

The resonance layer uses Mathlib 4.19.0 (commit \texttt{c44e0c8ee63c}, full hash in the audit record). Its six original modules establish simultaneous approximation via Haar integration and Stone--Weierstrass, rational linear independence via Eisenstein and the power basis, strict-cycle construction including least period, open persistence and the Baire-category result, separated finite cycle families at compatible rational parameters, and the final statistical counterfamily. The six original resonance modules contain 52 theorem declarations; the arithmetic module contains 138. The supplementary module \texttt{Paper2Publication.lean} contains four additional declarations: the real endpoint criterion, a bound on the perturbed divisor, an explicit near-two counterfamily and the exact denominator-trap step. A second supplementary module, \texttt{PublicationBridges20261209.lean}, establishes persistence for finite collections, the explicit near-two existence statement with absolute error and square-root threshold, exact denominator and rational-cycle parity statements, and the density-zero bound for the set of integers that never descend. All 201 named theorem declarations have been compiled and their axioms inspected. The dependencies of the principal results are the usual Lean foundations (propositional extensionality, classical choice, and quotient soundness), not a new assumption of the conclusion or an admitted proof.

\small
\begin{longtable}{@{}>{\raggedright\arraybackslash}p{.33\linewidth}>{\raggedright\arraybackslash}p{.62\linewidth}@{}}
\caption{Correspondence between the numbered results and Lean declarations. R denotes \texttt{CollatzResonance}; P denotes \texttt{CollatzPerturbations}. A row may require several declarations and the elementary interpretation of their hypotheses.}\label{tab:formal}\\
\toprule Result & Namespace and declaration(s)\\\midrule\endfirsthead
\toprule Result & Namespace and declaration(s)\\\midrule\endhead
Theorem~\ref{thm:res}: strict cycles, least period & R: \texttt{real\_root}, \texttt{resonance\_periodic}\\
Theorem~\ref{thm:stat}: fibres and quantified descent & P: \texttt{parity\_fibre\_bijection}, \texttt{natural\_density\_one\_descent}, \texttt{never\_descend\_density\_zero}; R: \texttt{rational\_floorMap\_eq}\\
Lemma~\ref{lem:indep}: slope independence & R: \texttt{slope\_independent}\\
Lemma~\ref{lem:kronecker}: simultaneous approximation & R: \texttt{kronecker\_approx}\\
Lemma~\ref{lem:persistence}: persistence & R: \texttt{finite\_strict\_persistence}, \texttt{strictParameters\_edges}, \texttt{strictParameters\_cycle}\\
Corollary~\ref{cor:open}: large cycle families & R: \texttt{separatedCycles\_open}, \texttt{resonance\_separatedCycles}, \texttt{separatedCycles\_in\_interval} (separated subfamily)\\
Corollary~\ref{cor:generic}: topological genericity & R: \texttt{generic\_largeStrict}, \texttt{generic\_cycles\_in\_interval}\\
Lemma~\ref{lem:code}: joint code & P: \texttt{jointCode\_exact}, \texttt{jointCode\_bijection}\\
Corollary~\ref{cor:fibres}: parity fibres & P: \texttt{parity\_fibre\_bijection}, \texttt{jointCode\_mod\_invariant}\\
Lemma~\ref{lem:rationaldense}: compatible rational parameters & R: \texttt{compatible\_rational\_in\_interval}\\
Corollary~\ref{cor:countermodel}: near-two counterfamily & R: \texttt{near\_two\_counterfamily}, \texttt{counterfamily\_near\_two}; P: \texttt{parity\_fibre\_bijection}\\
Theorem~\ref{thm:mod4}: even-input rigidity & P: \texttt{rigidity\_mod4\_rational}; R: \texttt{rational\_floorMap\_eq}\\
Theorem~\ref{thm:rigid}: full itinerary rigidity & P: \texttt{full\_parity\_rigidity}\\
Lemma~\ref{lem:modpow}: congruence step & P: \texttt{agree\_step}, \texttt{scaled\_exact}, \texttt{scaled\_odd\_den}\\
Theorem~\ref{thm:prefix}: finite parity agreement & P: \texttt{parity\_agreement\_strength}, \texttt{finite\_parity\_agreement}\\
Lemma~\ref{lem:trap}: exact denominator trap & P: \texttt{trap\_exact}, \texttt{trap\_denominator\_divisible}; R: \texttt{exact\_trap\_step}\\
Theorem~\ref{thm:escape}: fixed-integer escape & P: \texttt{fixed\_integer\_escape}, \texttt{fixed\_integer\_height}, \texttt{fixed\_integer\_no\_repeat}\\
Theorem~\ref{thm:ratcycle}: exact rational cycles & P: \texttt{rational\_cycle\_exact\_period}, \texttt{rational\_cycle\_word}, \texttt{rational\_cycle\_word}, \texttt{cycle\_den\_odd}\\
Endpoint formula \eqref{eq:endpoint} & R: \texttt{endpoint\_real}; P: \texttt{endpoint\_finite\_transfer}\\
Bounds on the family \eqref{eq:params} & R: \texttt{divisor\_bounds}; P: \texttt{parameter\_gap}, \texttt{qj\_odd}, \texttt{qj\_unit}\\
\bottomrule
\end{longtable}
\normalsize

The correspondence in Table~\ref{tab:formal} records the principal formal statements and their relation to the eighteen numbered results. For example, the near-two counterfamily theorem uses a single rational parameter for the separated strict cycles, the floor-map identity and the finite-horizon descent estimate. The parity-fibre result applies at the same parameter by its coprimality hypotheses. Separation of the cycles is a sufficient condition for distinctness. For Corollary~\ref{cor:open}, Lean verifies an open dense separated subfamily and the finite-collection persistence lemma; the identification with the larger open set of all distinct strict cycles follows by applying persistence. The density-zero assertion is formalised as an exact quantified counting bound; its expression in ordinary limit notation and the real-limit interpretations of parameter inequalities are elementary analytical translations. The variable-offset comparison is contextual and is not part of the formalisation. The code, dependency versions, full axiom audit and instructions for reproducing the verification accompany the article.

\section{Conclusion}
Changing the divisor exposes a marked difference between finite and global properties of Collatz-type maps. At resonant divisors, balanced real trajectories can be rounded to positive integer cycles with prescribed parity words and arbitrarily large minima. These cycles survive small parameter changes. Meanwhile, by classical relatively prime mapping theory, a large class of rational floor maps has ordinary parity frequencies and density-one descent. The new question answered here is their coexistence with arbitrarily many large cycles when only the divisor is changed and kept arbitrarily near two. The exact rational deformation makes a complementary point: arbitrarily long uniform parity agreement with the ordinary map can coexist with forced denominator escape from any fixed positive integer.

These results do not remove the central difficulty of the original conjecture. They isolate why convergence or cycle exclusion cannot be obtained merely by transferring finite parity or statistical properties from neighbouring models. The special arithmetic of the integer-valued map at divisor two is an essential part of the question.

\section*{Research provenance}
The basic research premnise of investigating division by numbers other than two and the subsequent marshalling of the investigation was human-directed, with extensive use of ChatGPT in the development of mathematical formulations, arguments, Lean formalisation and manuscript preparation. The formal proof sources and audit accompany the article; the computer-checked results and the scope of the analytical interpretations are specified in Section~\ref{sec:verification}.

\newcommand{\mainresult}[1]{\par\smallskip\noindent\colorbox{blue!4}{\parbox{\dimexpr\linewidth-2\fboxsep\relax}{\textbf{#1}}}\par\smallskip}
\newpage
\section*{Appendix A: What is special about dividing by two? A reader's guide to divisor perturbations in the Collatz problem}

\textbf{Why change the Collatz rule?}

The Collatz conjecture concerns a simple process. Start with any positive whole number. If it is even, divide it by two. If it is odd, multiply it by three and add one. Repeat with the result. The conjecture is that, whatever number we started with, we eventually reach one.

Multiplying an odd number by three and adding one always gives an even number. So we can combine that operation with the halving that must follow it. We then have a shorter version of the same process:
\[
\text{Even:}\quad n\longmapsto \frac{n}{2},
\qquad
\text{Odd:}\quad n\longmapsto \frac{3n+1}{2}.
\]
For example, starting at 7 gives
\[
7\to11\to17\to26\to13\to20\to10\to5\to8\to4\to2\to1\to2\to\cdots.
\]
The numbers may grow for a while, but here they eventually enter the repeating cycle $1\to2\to1$. We do not know how to prove that this happens for every positive integer.

In trying to understand the conjecture, we asked whether changing the divisor might make the problem easier. Suppose we divide by 1.6, or 1.9, or 1.999, rather than by two. If we could understand these neighbouring systems and establish that their behaviour persists as the divisor approaches two, might that tell us something about Collatz itself?

This is a useful approach in many areas of science and mathematics. But there is a complication here. Division by two, applied as above, always gives a whole number. Division by almost any nearby number does not. How we deal with that fractional part may make a fundamental difference.

We therefore consider two different experiments. In both, we replace the divisor two by a number $d$, but keep the multiplication by three and addition of one unchanged.

\noindent\begin{tabularx}{\linewidth}{@{}p{.25\linewidth}YY@{}}
\toprule
 & \textbf{Experiment 1: round down} & \textbf{Experiment 2: keep the fraction} \\
\midrule
After division & Discard the fractional part. & Retain the exact answer as a fraction. \\
Next step & Use the parity of the resulting integer. & Use a consistent definition of parity for fractions with odd denominators. \\
Question & Do neighbouring integer maps have the same tendency to converge? & Can the same sequence of odd and even decisions preserve the long-term behaviour? \\
\bottomrule
\end{tabularx}

Both experiments agree with ordinary Collatz on integer starts if $d=2$. What we find is that, as we approach two, neither preserves all the behaviour that would be needed for a proof of the conjecture.

\newpage
\section{Experiment 1: making exact cycles by rounding down}

In the first experiment, after every division we round down to the nearest whole number that is not larger than the result. For instance, choose $d=\sqrt{3}\approx1.73205$.
\[
9\;\xrightarrow[\text{round down}]{(3\times9+1)/d\approx16.166}\;16
\;\xrightarrow[\text{round down}]{16/d\approx9.238}\;9.
\]
We have returned to 9, using the odd rule first and the even rule second. Since the rules are deterministic, this sequence will repeat indefinitely. It never reaches a smaller number.

One example is not particularly interesting on its own. The reason for examining this example is that it suggests a way to choose the divisor to obtain cycles systematically.

\subsection*{Balancing multiplication and division}

Temporarily ignore the addition of one and the rounding. An odd step then multiplies the number by $3/d$, and an even step multiplies it by $1/d$. In our two-step example, the combined multiplication is
\[
\frac{3}{d}\times\frac{1}{d}=\frac{3}{d^2}.
\]
If $d=\sqrt{3}$, that factor is exactly one. Growth on one step is precisely compensated by shrinkage on the other.

Now imagine a longer sequence of $\ell$ steps, of which $k$ are odd. Regardless of the order, we multiply by three $k$ times and divide by $d$ a total of $\ell$ times. The net multiplier is $3^k/d^\ell$. To balance it, set
\[
\frac{3^k}{d^\ell}=1
\qquad\Longleftrightarrow\qquad
d=3^{k/\ell}.
\]
We call such a divisor a \emph{resonance}. Some examples are:

\begin{center}
\begin{tabular}{ccc}
\toprule
Odd steps / total steps & Resonant divisor & Approximate value \\
\midrule
$1/2$ & $3^{1/2}$ & 1.732051 \\
$3/5$ & $3^{3/5}$ & 1.933182 \\
$5/8$ & $3^{5/8}$ & 1.987013 \\
\bottomrule
\end{tabular}
\end{center}

We can find resonances arbitrarily close to two, including from below. The fraction $k/\ell$ merely has to approach $\log_3 2$, approximately $0.63093$. Two itself is never exactly a resonance, since no positive integer power of two equals a positive integer power of three.

\mainresult{The first result: at every resonance $d=3^{k/\ell}$ with $0<k<\ell$ and the fraction $k/\ell$ in lowest terms, there are exact integer cycles of length $\ell$ with any prescribed ordering of the $k$ odd steps and $\ell-k$ even steps. Their smallest value can be made as large as we wish.}

The last point matters: for a fixed such divisor and parity pattern, the result is not just one cycle, but infinitely many different cycles with that pattern. It does not mean that we can choose every possible cycle length at the same divisor.

\newpage
\section{Why the balancing argument is not enough}

If the multiplication and division balance, it is tempting to assume that the rounded map will return to its starting point. But we have so far ignored precisely the features that determine the actual numbers: the added one, the rounding, and the need for the next number to be odd or even as prescribed. A small error can change the parity, and thus change which rule applies next.

To understand the proof, consider what must happen for a single rounded step. Suppose we want a number $x$ to map to the integer $y$. The quotient before rounding must be somewhere between $y$ and $y+1$. For example, any quotient between 16 and 17, excluding 17, rounds down to 16. A quotient well inside this interval is useful: a sufficiently small disturbance will still give 16. We say the rounding is \emph{strict} if the quotient is strictly between the two integers.

The proof works by constructing a full cycle in which every step has such a margin.

\subsection*{Step 1. Build a real-valued template that closes}

We prescribe the desired sequence of odd and even operations first, even though the intermediate numbers are not yet integers. At a resonance, their main multiplication factors balance. We then account for the addition of one and introduce a carefully chosen small rounding loss at each step, the same in numerator units at every step. Its value is chosen so that these corrections also balance: the template returns exactly to its starting value and every step has a positive margin for rounding. This works for an arbitrarily large real starting value.

\subsection*{Step 2. Find integers with the right parities}

Imagine increasing the starting value through integers of the required parity. Each intermediate position in the template moves at its own constant rate. We need all positions to be close, simultaneously, to integers of their respective prescribed parities. It is not enough for just one or two positions to be close.

This is where the proof uses Kronecker's simultaneous approximation theorem. Roughly, if the rates of movement, together with one, have no rational linear dependence, the positions modulo two can come as close as we like to their specified targets (zero for an even integer, one for an odd integer). The arithmetic of the powers of a root of three ensures precisely this independence when $k/\ell$ is in lowest terms. We can therefore select an arbitrarily large starting integer that makes all the intermediate positions sufficiently close to the correct integers.

\subsection*{Step 3. Turn the template into an exact cycle}

Replace each intermediate position by the integer of the right parity that is close to it. Because the errors can be made smaller than the rounding margins from Step 1, the proposed integer transitions are all exact transitions of the rounded rule. We return to the same starting integer. A shorter cycle could only arise if the whole pattern repeated a smaller pattern: the repetition count would then divide both $k$ and $\ell$. As these are coprime, this is impossible.

There is a further consequence that we exploit in the next result. Each of these cycles remains a cycle, with exactly the same integer states, if we make a sufficiently small change in the divisor. For a finite collection of cycles, we can find a small interval of divisors in which they all survive. The construction is not therefore confined to the special, irrational resonance values.

\newpage
\section{Why the statistics seem to favour convergence}

A different approach to Collatz is to study how often the odd and even rules are used. We refer to the record of these choices as a \emph{parity word}: for example, OEE means applying the odd rule and then the even rule twice.

For ordinary Collatz, look at the first two decisions from each of four consecutive starts:
\begin{center}
\begin{tabular}{cccc}
\toprule
Starting value & First result & Second result & Parity word\\
\midrule
1 & 2 & 1 & OE\\
2 & 1 & 2 & EO\\
3 & 5 & 8 & OO\\
4 & 2 & 1 & EE\\
\bottomrule
\end{tabular}
\end{center}
Each of the four possible two-letter words occurs once. This is not a coincidence. Across any complete block of $2^t$ consecutive starting numbers, every possible word of length $t$ occurs exactly once. Three decisions give eight equally common words, four give sixteen, and so on. We obtain the same finite statistics as tossing a fair coin, even though the process is entirely deterministic.

One odd step and one even step have a combined multiplicative effect of $3/d^2$, ignoring additions and rounding as before. At $d=2$, that is $3/4$. The corresponding average multiplication factor per step, in the geometric-mean sense, is
\[
\sqrt{\frac{3}{d^2}}=\frac{\sqrt{3}}{d}.
\]
Whenever $d>\sqrt{3}$, this is less than one. Among the equally frequent long parity words, most have approximately equal numbers of odd and even steps. Provided the starting number is large enough, the bounded effect of the added ones cannot offset the resulting multiplicative shrinkage. Such a trajectory will eventually be smaller than where it started.

There are neighbouring rounded maps for which precisely the same statistical argument works. If the divisor is a reduced fraction $p/q$, with $p$ even and not divisible by three, every length-$t$ parity word occurs equally often over a block of $p^t$ starts. For instance, $d=16/9$ gives each two-letter word 64 times in a block of 256 starts. The proof records not just the parity at each step but the remainder in integer division; the two together identify the starting residue class. Summing over the possible remainders gives the equal parity frequencies. This is a special case of established work on generalised Collatz maps, not a new statistical theorem in its own right.

\mainresult{For these rational divisors above $\sqrt{3}$, the proportion of positive integers whose trajectory eventually goes below its starting number tends to one as we consider larger and larger ranges of starts. This property is called density-one descent.}

This statement is about the proportion of starting numbers, not the behaviour of every individual orbit. In particular, counting finite patterns across many starts does not tell us that the decisions along any particular infinite trajectory are independent coin tosses.

\newpage
\section{The main result for rounded maps: good statistics, large cycles}

The question is whether the statistical properties just described are sufficient to rule out large cycles near the original divisor. We can now build an example combining both parts of the analysis.

Take the resonance $d=3^{5/8}\approx1.987013$. At this divisor, the following eight-step cycle exists and has strict rounding margins. The same cycle survives at the nearby rational divisor $d=1448/729\approx1.986283$.

\begin{center}
\small
\begin{tabular}{rrrr}
\toprule
Current value & Operation & Quotient at $1448/729$ & Rounded result \\
\midrule
317 & Odd & 479.287 & 479 \\
479 & Odd & 723.965 & 723 \\
723 & Odd & 1092.493 & 1092 \\
1092 & Even & 549.771 & 549 \\
549 & Odd & 829.691 & 829 \\
829 & Odd & 1252.591 & 1252 \\
1252 & Even & 630.323 & 630 \\
630 & Even & 317.175 & 317 \\
\bottomrule
\end{tabular}
\end{center}

The divisor is exact; the quotients are displayed to three decimal places. Notice that we have not merely found a different divisor with a cycle. The numerator 1448 is even and not divisible by three, and the divisor is above $\sqrt{3}$. Thus the map also enjoys exact uniform finite parity frequencies and density-one descent. Nevertheless, starting at 317, it never reaches any smaller value.

\mainresult{The second result: however close to two we insist the divisor be, however many distinct large cycles we request, and however large we require their smallest values to be, a single rational divisor strictly below two can be chosen with all these cycles, uniform finite parity frequencies and density-one descent.}

The proof is to choose a resonance in the desired neighbourhood, use the first result repeatedly to construct the required cycles, and retain them by their strict rounding margins. There is an open interval of divisors in which the whole finite collection survives. Rational divisors with the requisite arithmetic properties occur in every such interval, so we choose one of them. The divisor may depend on how many cycles we request and on our chosen lower bound.

The paper goes further: there is a dense set of real divisors between one and three (a countable intersection of open sets) with infinitely many distinct cycles of unbounded minimum. This is a topological statement: such parameters occur within every neighbourhood. It does not imply that they occur for almost every divisor in the sense of measure, nor that any particular compatible rational divisor has infinitely many cycles.

\newpage
\subsection*{The second finding in plain English: almost every is not every}

Imagine that every number is sent on a journey according to the Collatz rules. At each step, an odd number tends to grow and an even number shrinks. The statistics of these decisions, taken across starting numbers, are rather like tossing a fair coin. The balance of growth and shrinkage suggests that numbers should generally become smaller.

What we have found is that this statistical behaviour is not unique to Collatz. We can change the divisor from two to another number very close to two, rounding down after each division, and construct systems in which:
\begin{itemize}
\item The frequencies of every finite sequence of odd and even decisions are exactly the same as in ordinary Collatz.
\item Almost every starting number eventually becomes smaller than itself, in the sense that the proportion that do so tends to one.
\item Nevertheless, some numbers are trapped in repeating cycles. We can ask for as many distinct cycles as we like, with every number in them larger than any threshold we choose.
\end{itemize}

\subsubsection*{How can both things be true?}

Think about the perfect squares.
\begin{center}
\begin{tabular}{rrr}
\toprule
Positive integers considered & Number of squares & Percentage\\
\midrule
100 & 10 & 10\%\\
10,000 & 100 & 1\%\\
1,000,000 & 1,000 & 0.1\%\\
100,000,000 & 10,000 & 0.01\%\\
\bottomrule
\end{tabular}
\end{center}
The proportion of square numbers tends to zero, yet there are infinitely many of them. Similarly, the proportion of starting numbers that never become smaller can tend to zero without there being no such numbers. The smallest number in each cycle is precisely such an exception: it can never reach anything smaller than itself.

\subsubsection*{Why does this matter for Collatz?}

One promising route towards proving the conjecture is to establish that every starting integer greater than one eventually reaches a smaller integer. Applying that argument again and again would necessarily take us to one.

Our result demonstrates that even systems with exactly the right finite parity statistics, and in which almost every starting number eventually becomes smaller, can still contain arbitrarily large cycles. The statistical argument can be entirely correct and still miss precisely the exceptional numbers that would disprove the conjecture if they occurred in ordinary Collatz.

This does not show that there are such exceptions at divisor two. It shows that these statistical properties alone cannot rule them out, and that some additional property of ordinary Collatz is needed.

\newpage
\section{Experiment 2: keep exact fractions}

Perhaps rounding was the problem. Can keeping exact fractions make the rule behave more like Collatz as the divisor approaches two?

We now work with exact fractions having odd denominators. We call such a fraction odd if its numerator is odd, and even if its numerator is even. For instance, $7/9$ is odd and $8/9$ is even; ordinary whole numbers have denominator one and retain their usual parity. Multiplying or dividing the numerator and denominator by the same odd number does not change the definition. We retain the exact result after each division.

We choose a family of divisors with a particular arithmetic structure. Let $j$ be a positive whole number and use
\[
d_j=\frac{2\,3^{2j}}{3^{2j}+2^j}.
\]
In either branch the even numerator cancels the factor of two in this divisor, keeping the denominator odd. The table gives the guaranteed number of matching parity decisions for any integer start.

\begin{center}
\begin{tabular}{rrl}
\toprule
$j$ & Divisor $d_j$ (approx.) & Guaranteed matching decisions \\
\midrule
1 & 1.636363636 & 2 \\
2 & 1.905882353 & 3 \\
3 & 1.978290366 & 4 \\
5 & 1.998916741 & 6 \\
10 & 1.999999413 & 11 \\
\bottomrule
\end{tabular}
\end{center}

This family was chosen not merely to give numbers close to two, but to preserve a property of the arithmetic modulo powers of two. To see the effect, take the first divisor, $18/11$, and start at one. Compute the exact odd step:
\[
\frac{3\times1+1}{18/11}=\frac{22}{9}.
\]
Its numerator is even, so the next step divides by $18/11$, giving $121/81$. Compare the two trajectories:
\[
\begin{array}{rcccccc}
\text{Ordinary:}&1&\to&2&\to&1&\to\cdots\\[3pt]
\text{Exact fractions:}&1&\to&22/9&\to&121/81&\to\cdots\\[3pt]
\text{Decisions:}&\text{O}&&\text{E}&&\text{O}&
\end{array}
\]
The numbers already differ but the decisions shown agree. For this first divisor two decisions are guaranteed; further agreement may occur as here. Increasing $j$ extends the guarantee.

\mainresult{The third result, part one: for any prescribed finite number of decisions, we can choose a divisor as close to two as we like for which every nonnegative integer starting value follows the same initial odd/even decisions as ordinary Collatz.}

The proof uses binary arithmetic. Agreement modulo $2^k$ means that $k$ low-order binary places agree (for an odd-denominator fraction this is defined by cross multiplication). Our chosen divisor is two times a fraction of odd numbers that differ by exactly $2^j$. Its reciprocal correction therefore preserves agreement modulo $2^j$. Each step uses the same odd or even rule as long as the parity agrees; division by two can cost one place of binary agreement. We start with exact agreement and have enough binary places in reserve to protect the first $j+1$ decisions, including the decision at the starting value. The guarantee is for all integer starts, not just small or selected ones.

\newpage
\section{Matching decisions does not preserve cycles}

The surprising part is what happens to the denominators. Continue the exact calculation from one with $d_1=18/11$:
\[
1\ \longrightarrow\ \frac{22}{9}\ \longrightarrow\
\frac{121}{81}\ \longrightarrow\ \frac{814}{243}\ \longrightarrow\ \frac{4477}{2187}\ \longrightarrow\ \cdots
\]
These fractions are in lowest terms. Their denominators are respectively $1,3^2,3^4,3^5,3^7,\ldots$. They never go back. For comparison, the ordinary trajectory started at one repeats after just two steps.

\subsection*{How the proof of denominator growth works}

Dividing by $d_j$ is equivalent to multiplying by
\[
\frac{3^{2j}+2^j}{2\,3^{2j}}.
\]
We can account for what happens to the powers of three in the denominator, after all possible cancellation. Suppose a fraction has reduced denominator $3^e$, with $e\geq2$, so its numerator is not divisible by three.

\begin{itemize}
\setlength{\itemsep}{2pt}
\item An even step introduces $2j$ additional factors of three in the denominator and cancels none of them.
\item An odd step also introduces $2j$ factors, but the multiplication by three and addition of one allow exactly one factor of three to cancel. The exponent still grows by $2j-1$.
\end{itemize}

For example, the odd step from $121/81$ at $j=1$ first gives $3(121/81)+1=444/81$. Multiplication by $11/18$ and reduction give $814/243$: the exponent in the denominator rises from four to five. The reasoning is important because we are measuring the denominators \emph{after} reducing the fractions, not just retaining ever-larger unreduced representations of the same number.

For $j\geq1$ both types of step increase the exponent. Once we have entered this situation, the reduced denominator strictly increases at every step. By choosing $j$ sufficiently large, any fixed positive integer start enters it immediately. (An even starting integer divisible by a high power of three may require a larger $j$.)

\mainresult{The third result, part two: from any fixed positive integer, all sufficiently close members of this family have strictly growing reduced denominators after the first step. Their exact rational orbits can never become periodic, despite the agreement of arbitrarily long initial parity sequences with ordinary Collatz.}

A fraction in lowest terms has a unique positive denominator. If the denominators never repeat, the values cannot repeat either. This does \emph{not} mean that the numerical values necessarily grow without bound: large denominators can belong to fractions of any size. Nor does it prove that the perturbed map has no rational cycles at all; the paper actually constructs cycles reached from other, rational starting values.

\newpage
\subsection*{The third finding: the same decisions, different journeys}

Suppose we change the divisor from two to something extremely close to two, but this time keep the exact fractions rather than rounding down.

We can choose the new divisor so that, whatever whole number we start with, the modified system makes exactly the same odd/even decisions as ordinary Collatz for the first 100, 1,000 or even a million steps. But following the same instructions does not necessarily mean arriving at the same destination.

As a small illustration, start at one and use the divisor $18/11$. This divisor guarantees the first two decisions agree, and in this example the first four agree. Look at the resulting numbers:
\begin{center}
\begin{tabular}{clll}
\toprule
Step & Ordinary Collatz & Modified system & Denominator in modified system\\
\midrule
0 & $1$ & $1$ & $1$\\
1 & $2$ & $22/9$ & $9$\\
2 & $1$ & $121/81$ & $81$\\
3 & $2$ & $814/243$ & $243$\\
4 & $1$ & $4477/2187$ & $2187$\\
\bottomrule
\end{tabular}
\end{center}

The denominators in the modified system are 1, 9, 81, 243, 2187, and the proof establishes that they keep increasing forever, even after the fractions have been simplified as far as possible. The ordinary Collatz sequence has already repeated; the modified one can never return to a number it has previously visited. It cannot enter a cycle.

The point is not that the example divisor is particularly close to two. It is that we can choose members of the family arbitrarily close to two whilst preserving arbitrarily long initial sequences of parity decisions. From any fixed positive integer start, the growing-denominator behaviour is guaranteed for all sufficiently close members of that family.

\subsubsection*{What does this tell us?}

The second finding was about matching the \emph{frequencies} of decisions across a population of starting numbers. The third is stronger in a different sense: we can match the \emph{individual decisions}, in order, for as many initial steps as we specify, simultaneously for all integer starts. Neither type of agreement is sufficient to establish the same long-term behaviour.

There is an important distinction here. Growing denominators do not imply growing numerical values: for instance, $1/9$, $1/81$ and $1/729$ get progressively smaller. The proof shows that these exact rational trajectories cannot repeat, not that their values necessarily grow without bound. Nor does it establish a non-repeating trajectory for ordinary Collatz.

\newpage
\section{What have we learnt about Collatz itself?}

When we look at a nearby mathematical system, we may be interested in several quite different notions of similarity. In our first experiment, the rules are numerically close to ordinary Collatz and have the same finite parity frequencies. In the second, the individual parity choices agree, for as many initial steps as we stipulate. Yet in neither case does that establish the global property in which we are interested.

Even numerical agreement on a very long but finite integer trajectory is not enough. For example, with rounding at $d=1.99$ the even input 4 maps to 2, just as it does under Collatz. But 400 maps to 201, rather than 200: the small difference in the divisor has accumulated enough to change the integer answer. For any selected finite collection of ordinary steps we can choose a divisor sufficiently close to two from below to obtain exactly those steps. There is no single such closeness that guarantees identical behaviour across all integers.

It is helpful to distinguish what each experiment preserves, and what it does not.

\noindent\begin{tabularx}{\linewidth}{@{}p{.23\linewidth}YY@{}}
\toprule
 & \textbf{Rounded model} & \textbf{Exact rational model} \\
\midrule
What agrees? & The frequencies of all finite parity words across starting integers; density-one descent also holds at the selected rational divisors. & The individual parity decisions from every integer start, for an arbitrarily long prescribed initial sequence. \\
What can go wrong? & There can be arbitrarily many distinct integer cycles, at arbitrarily large values, arbitrarily close to divisor two. & For a fixed positive integer and sufficiently close divisors in our family, its reduced denominators grow forever and its orbit cannot repeat. \\
What is not shown? & A nontrivial cycle at divisor two. & Numerical divergence or a nonperiodic integer orbit at divisor two. \\
\bottomrule
\end{tabularx}

There is also a converse result in the paper that helps explain the difficulty of making a genuinely different model. If a map on the nonnegative integers has exactly the same infinite sequence of parities as ordinary Collatz for \emph{every} start, the map must be ordinary Collatz. The reason is that those successive parity decisions distinguish integers: knowing the first $t$ decisions determines the starting integer modulo $2^t$, and knowing them all therefore identifies the integer. Preserving the entire itinerary (not just a finite prefix or its statistics) leaves no freedom for a different integer map.

Our initial hope was that studying easier neighbouring problems might provide a way back to the original one. The experiments have instead identified some limits to that approach. The exact arithmetic information lost in a perturbation matters; knowing that almost every number descends or that finite even/odd patterns agree is not sufficient to recover the desired conclusion. Further structure is needed to address the exceptional trajectories that the conjecture is concerned with.

The contribution is therefore not a proof or disproof of Collatz. It is a mathematical account of how closely related systems can behave differently, and why these particular sorts of approximation cannot, on their own, establish convergence. The principal arithmetic and resonance proofs in the research paper are formalised in Lean; its verification section sets out the precise scope of that formalisation.

\end{document}